\documentclass{article}

\usepackage{amsthm,amssymb,amsmath,authblk}
\usepackage{hyperref}
\usepackage[dvipsnames]{xcolor}
\usepackage{tikz}
\usetikzlibrary{backgrounds,decorations.pathmorphing, calc, positioning}
\usepackage{mathtools}
\usepackage{orcidlink}
\usepackage[shortlabels, inline]{enumitem}
\usepackage{ifthen}
\usepackage{float}
\usepackage{todonotes}
\usepackage{nicefrac}
\usepackage{dirtytalk}
\usepackage{tipa}

\newtheorem{theorem}{Theorem}

\newtheorem{lemma}[theorem]{Lemma}

\theoremstyle{definition}

\newtheorem{observation}[theorem]{Observation}

\pgfdeclarelayer{edgelayer}
\pgfdeclarelayer{nodelayer}
\pgfsetlayers{background,edgelayer,nodelayer,main}
\tikzset{
	treeedge/.style={draw=LimeGreen!75!black, line width=1.5pt, line cap=round},
	cycleedge/.style={draw=BurntOrange, line width=1.5pt, line cap=round},
	matchedge/.style={draw=MidnightBlue, line width=1.5pt, line cap=round},
	freeedge/.style={draw=black!55, line width=1.5pt, line cap=round, dash pattern=on 3.5pt off 3pt},
	stubedge/.style={draw=black!35, line width=1.5pt, line cap=round},
	dvert/.style={circle, fill=black, inner sep=1.4pt},
	zvert/.style={circle, draw=black, fill=white, line width=1pt, inner sep=1.7pt},
	steparrow/.style={-stealth, line width=.8pt, black!70},
	nedge/.style={draw=Mulberry, line width=1.5pt, line cap=round},
	pathhl/.style={draw=Goldenrod!45, line width=7pt, line cap=round, line join=round},
}

\newcommand{\bound}{\ensuremath{\delta}}

\DeclareMathOperator{\odd}{odd}

\newcommand{\J}{\ensuremath{H}}

\title{A short proof of the 3-Decomposition Conjecture}

\author{\textbf{Irene Heinrich\ \orcidlink{0000-0001-9191-1712} and Lena Volk \orcidlink{0009-0004-3113-9205}} \\
	\normalsize{\texttt{irene.heinrich@uni.lu, volk@mathematik.tu-darmstadt.de}}}
\date{\today}

\begin{document}
	
	\maketitle
	
	\begin{abstract}
		The 3-decomposition conjecture states that the edge set of every connected cubic graph can be partitioned into a spanning tree, a 2-regular graph, and a matching.
		Recently, Ma announced a proof of the 3-decomposition conjecture.
		We present a substantially shorter proof.
		Beyond shortening the proof, our approach provides a more streamlined and conceptually unified presentation of the underlying argument.
	\end{abstract}

	\section{Introduction}
	All graphs in this article are finite and loopless (however, they might have parallel edges).
	A list of sub\-graphs~$G_1, G_2, \dots, G_k$ of  a graph $G$ is a \emph{decomposition} of $G$ if every edge of $G$ is an edge of precisely one of the graphs in the list. 
	For convenience, we call a 1-regular subgraph of $G$ a \emph{matching of $G$} (which is a slight abuse of standard graph terminology, where matchings are edge sets).
	A graph is \emph{cubic} (\emph{subcubic}) if every vertex is of degree (at most)~3. We call a graph \emph{fragile} if it is connected but for each cycle of the graph it holds that the removal of the edges of the cycle disconnects the graph.
	In this paper, we consider the following two conjectures of Hoffmann-Ostenhof, which are known to be equivalent (see Theorem~\ref{thm: 2dc3dc} below).
	
	\medskip
	\noindent \textbf{3-Decomposition Conjecture (3DC)~\cite{PhD-Hoff-Ost}}: \emph{Every connected cubic graph decomposes into a spanning tree, a 2-regular graph, and a (possibly empty) matching.}
	
	\medskip
	\noindent \textbf{2-Decomposition Conjecture (2DC)~\cite{2-Dec-Con}}: \emph{Every fragile subcubic graph decomposes into a spanning tree and a matching.}

	\begin{theorem}[Hoffmann-Ostenhof, see~\cite{2-Dec-Con}] \label{thm: 2dc3dc}
		The 2DC and the 3DC are equivalent.
	\end{theorem}
	
	Following its postulation, the 3DC was verified for cubic graphs which satisfy additional assumptions such as
	planarity~\cite{2-Dec-Con, Ozeki16},
	claw-freeness~\cite{AAA21, HongLY20},
	several generalizations of Hamiltonicity~\cite{AbdolhosseiniAH16, BachtlerK22, Li20}, and
	being of small tree-width~\cite{Alg-Bach-Hein, Heinrich2019}.
	Moreover, decompositions into a spanning tree, cycles, and (a bounded number of) length-2 paths~\cite{Fan-short-paths, LiC14} or star-forests~\cite{star-forest-fragile} were obtained.
	Also, reducible substructures
	were identified and
	applied~\cite{oli23, Alg-Bach-Hein, SAT}.
	Recently, Ma announced a proof of the 3DC~\cite{Ma26}, where the key ingredient is a decomposition theorem (see Theorem~\ref{thm: ma decomposition}). By~$V_i(G)$ we denote the set of degree-$i$ vertices of a graph $G$, $\mu(G) \coloneqq |E(G)|-|V(G)| + 1$ denotes the \emph{cyclomatic number} of $G$, and a  connected graph is \emph{bridgeless} if the removal of a single edge does not disconnect the graph. 
	
	\begin{theorem}[Ma~\cite{Ma26}] \label{thm: ma decomposition}
		If $G$ is a connected bridgeless subcubic graph with $|V_2(G)| \geq 2$, then $G$ decomposes into a matching~$M$, a (possibly empty) 2-regular graph, and a tree $T$ such that $V_2(G) \subseteq V(T)$ and $|E(M)| = \mu(G)$.
	\end{theorem}
	
	Using new arguments, we provide a shorter and, we hope, more accessible proof of the 3DC.
	The main differences between our proof and Ma's proof are:
	A) An equivalent reformulation of Theorem~\ref{thm: ma decomposition}, which allows us to avoid many technicalities. 
	B) We use Tutte's theorem on the existence of perfect matchings instead of Schönberger's theorem on matchings containing a prescribed edge.
	C) We consistently work on loopless multigraphs. In contrast, Ma's original proof consists of both results on multigraphs and simple graphs, which yields a significant translation effort. 

    Independently of this paper six days ago Kostochka, Ma, Wu, and Xiang uploaded a short proof of the 3-Decomposition Conjecture~\cite{Mashort}. 
    Our proof is substantially different to~\cite{Mashort}, in particular with regard to~A) and~B).

    \medskip
    \noindent \textbf{Declaration of AI use.} 
    For our proof, we extensively studied the paper of Ma~\cite{Ma26},
    whose AI declaration states that AI was used for preliminary
    exploration. After Ma's preprint appeared in August 2026, we had some initial discussions with ChatGPT and Claude about possible other approaches. The present paper, however, was written without the use
    of AI, with one exception: we used Claude Opus 5.5 to
    assist in generating the TikZ pictures.

 \section{Proof of the decomposition conjectures}

    The following statements are essential for our proof of the 3-Decomposition Conjecture.

	\begin{lemma}[Borse and Waphare~\cite{bor-waph, bor-waph2}] \label{lem: excluding-fragility}
		Let $G$ be a connected subcubic graph with $V_1(G) = \emptyset$ and let $U$ be a connected subset of $V(G)$ with $V_2(G) \subseteq U$.
		If $G-U$ contains a cycle, then $G$ is not fragile.	
	\end{lemma}

	By $\odd(G)$ we denote the number of odd-order components of a graph~$G$.
	\begin{theorem}[Tutte~\cite{Tutte-perf-match}] \label{thm: tutte-perfect-matching}
		A graph $G$ has a perfect matching if and only if every vertex subset $U \subseteq V(G)$ satisfies
		\begin{equation} \label{eq: tutte-condition}
			\odd(G-U) \leq |U|.
		\end{equation}
	\end{theorem}

	For $U \subseteq V(G)$ we set $\bound_G(U) \coloneqq \{uv \in E(G)\colon u \in U~\text{and}~v\notin U \}$ to be the set of boundary edges of $U$. 
	\begin{observation} \label{obs: counting-fun}
		For a connected subcubic graph $G$ and a subset $U \subseteq V(G)$ the Handshaking lemma implies:
		\begin{enumerate}[(i)]
			\item If $V_1(G) = \emptyset$, then $|V_3(G)|$ is even. \label{itm: no-leaves-even-order}
			\item $|\bound_G(U)| + 2 |E(G[U])| = \sum_{i=1}^{3} i|V_i(G) \cap U|$. In particular $|\bound_G(U)| \equiv |V_1(G) \cap U| + |V_3(G) \cap U| \mod 2$. \label{itm: boundary-order-parity}
		\end{enumerate}
	\end{observation}

	\begin{observation} \label{obs: parity}
		If $n = s+ \sum_{i=1}^k n^e_i + \sum_{j=1}^{k'} n^o_j$ such that $n$ and all $n^e_i$ are even numbers whereas all $n^o_j$ are odd, then
		$s \equiv k' \mod 2$.
		In particular, if $G$ is a graph of even order and $U \subseteq V(G)$, then
		$\odd(G-U) \equiv |U| \mod 2$.
	\end{observation}

	Now, we prove our new version of Theorem~\ref{thm: ma decomposition}. (See Lemma~\ref{lem: equiv-statements} for a proof that the statements are equivalent.)
	\begin{theorem} \label{lem: 3-decomp-for-subcubic}
		If $G$ is a connected bridgeless subcubic graph with $|V_2(G)| \geq 2$, then~$G$ decomposes into a matching, a (possibly empty) 2-regular graph, and a tree $T$ with $V_1(T) \subseteq V_2(G) \subseteq V(T)$.
	\end{theorem}

	\begin{proof}
        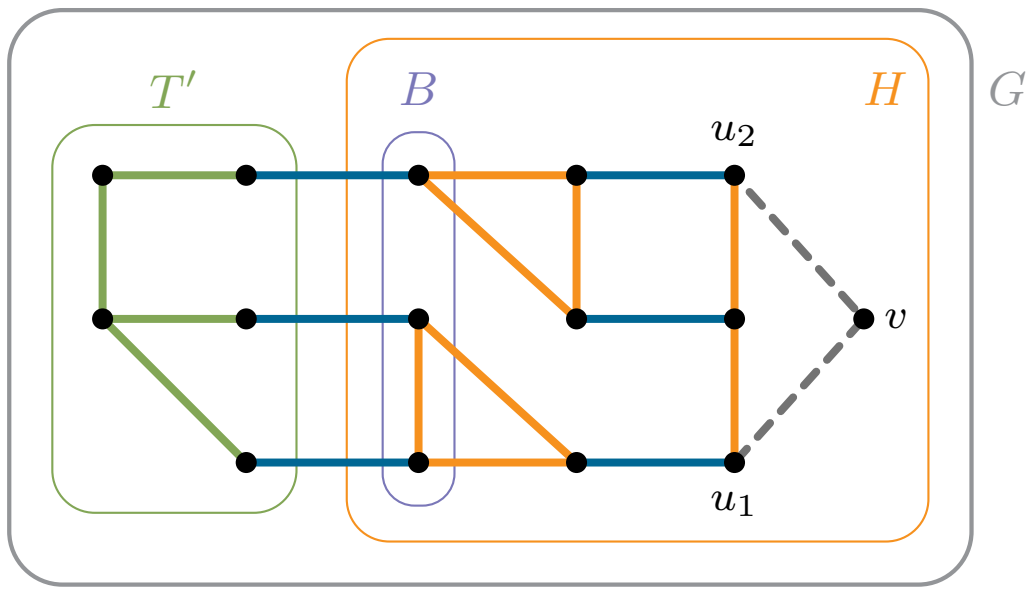
\begin{figure}[htb]
			\centering
			\begin{tikzpicture}[scale=.95, every label/.style={font=\footnotesize, inner sep=1.5pt}]
				\coordinate (t1) at (0,1); \coordinate (t2) at (0,2);
				\coordinate (t3) at (1,0); \coordinate (t4) at (1,1); \coordinate (t5) at (1,2);
				\coordinate (b1) at (2.2,0); \coordinate (b2) at (2.2,1); \coordinate (b3) at (2.2,2);
				\coordinate (h1) at (3.3,0); \coordinate (h2) at (3.3,1); \coordinate (h3) at (3.3,2);
				\coordinate (u1) at (4.4,0); \coordinate (m) at (4.4,1); \coordinate (u2) at (4.4,2);
				\coordinate (v) at (5.3,1);
				
				\draw[LimeGreen!75!black, rounded corners=8pt] (-.35,-.35) rectangle (1.35,2.35);
				\draw[Periwinkle, rounded corners=6pt] (1.95,-.3) rectangle (2.45,2.3);
				\draw[BurntOrange, rounded corners=8pt] (1.7,-.55) rectangle (5.75,2.95);
                \draw[Gray, thick, rounded corners=10pt] (-.65,-.85) rectangle (6.05,3.15);
                \node[font=\small, text=Gray] at (6.3,2.6) {$G$};
				\node[font=\small, text=LimeGreen!75!black] at (.5,2.6) {$T'$};
				\node[font=\small, Periwinkle] at (2.2,2.6) {$B$};
				\node[font=\small, text=BurntOrange] at (5.45,2.6) {$\J$};
				
				\draw[treeedge] (t3) -- (t1) -- (t2) -- (t5) (t1) -- (t4);G
				\draw[matchedge] (t3) -- (b1) (t4) -- (b2) (t5) -- (b3);
				\draw[matchedge] (h1) -- (u1) (h2) -- (m) (h3) -- (u2);
				\draw[cycleedge] (b1) -- (b2) -- (h1) -- (b1);
				\draw[cycleedge] (b3) -- (h3) -- (h2) -- (b3);
				\draw[cycleedge] (u1) -- (m) -- (u2);
				\draw[freeedge] (u1) -- (v) -- (u2);
				
				\foreach \p in {t1,t2,t3,t4,t5,b1,b2,b3,h1,h2,h3,u1,m,u2} \node[dvert] at (\p) {};
				\node[dvert, label=right:{$v$}] at (v) {};
				\node[font=\footnotesize, below=2pt] at (u1) {$u_1$};
				\node[font=\footnotesize, above=2pt] at (u2) {$u_2$};
			\end{tikzpicture}
			\caption{Notation for the induction step. The edges of $G-v$ are coloured according to the decomposition of~$G'$: edges of the tree $T'$ are green, edges of the 2-regular graph $C'$ orange, and edges of the matching $M'$ blue. The grey dashed edges $u_1v$ and $u_2v$ are not yet assigned (here $u_1u_2 \in E(C')$).}
			\label{fig: notation}
		\end{figure}

        We prove the statement by induction on $|V_2(G)|$.
		First assume that $|V_2(G)| = 2$.
		Let $U \subseteq V(G)$. If~$U = \emptyset$, then $\odd(G-U) = 0$ by Observation~\ref{obs: counting-fun}\ref{itm: no-leaves-even-order}.
		Otherwise let $O$ be an odd component of $G-U$.
		Since $G$ is bridgeless, we obtain $|\bound_G(O)| \geq 2$.
		At most two odd components of $G-U$ contain precisely one vertex of $V_2(G)$. In every other case
		$|\bound_G(O)|$ is odd by Observation~\ref{obs: counting-fun}\ref{itm: boundary-order-parity} and, hence, $|\bound_G(O)| \geq 3$.
		There are at most $3|U|$ edges in the boundaries of all components of~$G-U$.
		Altogether $3\odd(G-U) -2 \leq 
		3|U|$, yielding $\odd(G-U) \leq |U|$.
		Thus, by Theorem~\ref{thm: tutte-perfect-matching} the graph~$G$ has a perfect matching~$M$.
		The graph $G-E(M)$ decomposes into a 2-regular graph and path whose endvertices are the two vertices in $V_2(G)$.

		\noindent Now assume that $|V_2(G)| > 2$. The following notation is illustrated in Figure~\ref{fig: notation}. Choose $v \in V_2(G)$. The neighbours $u_1$ and $u_2$ of $v$ are distinct since $G$ is bridgeless.
		Let $G'$ be the graph obtained from $G-v$ by adding the edge $u_1u_2$.
		By induction~$G'$ decomposes into a matching $M'$, a 2-regular graph $C'$, and a tree $T'$ satisfying~$V_1(T') \subseteq V_2(G') \subseteq V(T')$.
		Set $B \coloneqq N_G[T']\setminus V(T')$ and $\J \coloneqq G-V(T')$. We observe the following properties:

		\begin{enumerate}
			\item[($\text{P}_1$)] $\bound_G(V(T')) \subseteq M'$, and
			\item[($\text{P}_2$)] $\text{for $x \in V(\J)$}\colon \deg_{\J}(x) = \begin{cases}
				2 &\text{if $x \in B \cup \{v\}$},\\
				3 &\text{otherwise}.
			\end{cases}$
		\end{enumerate}
        
		If $u_1u_2 \in E(T')$, then we obtain the desired decomposition of $G$ by keeping the decomposition of $G'$ as it is, except that we replace the tree-edge $u_1u_2$ by two tree-edges incident to $v$. 
		If $u_1u_2 \in E(M')$ and one of the endvertices, say $u_1$, is in $T'$, then again we preserve the decomposition of $G'$ with the one modification that $u_1u_2$ is removed, $u_1v$ becomes a tree-edge and $u_2v$ a matching-edge. Both cases are illustrated in Figure~\ref{fig: easy cases}.

        \begin{figure}[b]
		\centering
		\begin{tikzpicture}[scale=.6, every label/.style={font=\footnotesize, inner sep=1.5pt}]
			\begin{scope}
				\node[font=\footnotesize] at (1,2.2) {$G'$};
				\coordinate (u1) at (0,1); \coordinate (u2) at (2,1);
				\draw[stubedge] (u1) -- (-.65,1.35) (u1) -- (-.65,.6) (u2) -- (2.65,1.35) (u2) -- (2.65,.6);
				\draw[treeedge] (u1) -- (u2);
				\node[dvert, label=above:{$u_1$}] at (u1) {};
				\node[dvert, label=above:{$u_2$}] at (u2) {};
			\end{scope}
			\draw[steparrow] (3,1) -- (3.8,1);
			\begin{scope}[xshift=4.8cm]
				\node[font=\footnotesize] at (1,2.2) {$G$};
				\coordinate (u1) at (0,1); \coordinate (u2) at (2,1); \coordinate (v) at (1,.45);
				\draw[stubedge] (u1) -- (-.65,1.35) (u1) -- (-.65,.6) (u2) -- (2.65,1.35) (u2) -- (2.65,.6);
				\draw[treeedge] (u1) -- (v) -- (u2);
				\node[dvert, label=above:{$u_1$}] at (u1) {};
				\node[dvert, label=above:{$u_2$}] at (u2) {};
				\node[dvert, label=below:{$v$}] at (v) {};
			\end{scope}
			\node[font=\footnotesize] at (3.4,-.5) {(a) $u_1u_2 \in E(T')$};
			
			\begin{scope}[xshift=11.5cm]
				\begin{scope}
					\node[font=\footnotesize] at (1,2.2) {$G'$};
					\coordinate (u1) at (0,1); \coordinate (u2) at (2,1);
					\draw[treeedge] (u1) -- (-.65,1.35) (u1) -- (-.65,.6);
					\draw[stubedge] (u2) -- (2.65,1.35) (u2) -- (2.65,.6);
					\draw[matchedge] (u1) -- (u2);
					\node[dvert, label=above:{$u_1$}] at (u1) {};
					\node[dvert, label=above:{$u_2$}] at (u2) {};
				\end{scope}
				\draw[steparrow] (3,1) -- (3.8,1);
				\begin{scope}[xshift=4.8cm]
					\node[font=\footnotesize] at (1,2.2) {$G$};
					\coordinate (u1) at (0,1); \coordinate (u2) at (2,1); \coordinate (v) at (1,.45);
					\draw[treeedge] (u1) -- (-.65,1.35) (u1) -- (-.65,.6);
					\draw[stubedge] (u2) -- (2.65,1.35) (u2) -- (2.65,.6);
					\draw[treeedge] (u1) -- (v);
					\draw[matchedge] (v) -- (u2);
					\node[dvert, label=above:{$u_1$}] at (u1) {};
					\node[dvert, label=above:{$u_2$}] at (u2) {};
					\node[dvert, label=below:{$v$}] at (v) {};
				\end{scope}
				\node[font=\footnotesize] at (3.4,-.5) {(b) $u_1u_2 \in E(M')$, $u_1 \in V(T')$};
			\end{scope}
		\end{tikzpicture}
		\caption{Extending the decomposition of $G'$ to $G$ in the easy cases. Grey edges may belong to any part of the decomposition and remain unchanged.}
		\label{fig: easy cases}
	\end{figure}
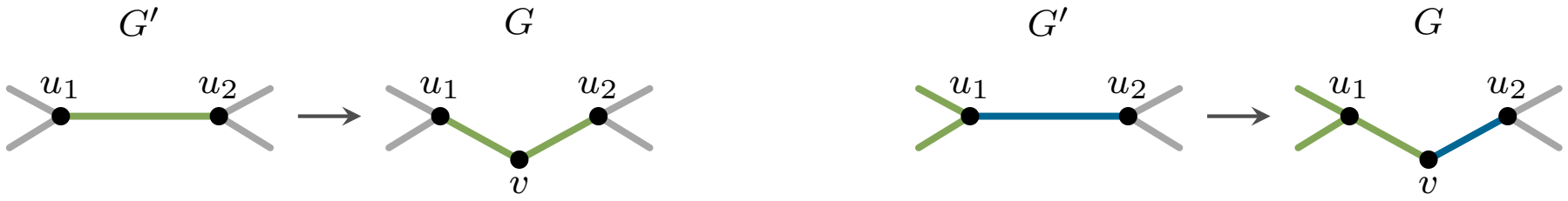
		
		Otherwise, either $u_1u_2 \in E(M')$ and $u_1, u_2 \in V(C')$ or $u_1u_2 \in E(C')$.
		We define a matching $M'_{\J}$ and a vertex $z$ depending on the respective  cases (illustrated in  Figure~\ref{fig: z and M'}):
		\begin{align*}
			\text{If $u_1u_2 \in E(C')$, then we set } & z \coloneqq v \text{ and } E(M'_{\J}) \coloneqq E(M') \cap E(\J). \\			
			\text{If $u_1u_2 \in E(M')$ and $u_1, u_2 \in V(C')$, then we set } & z \coloneqq u_1 \text{ and } E(M'_{\J}) \coloneqq (E(M') \cap E(\J)) \cup \{vu_2\}.
		\end{align*}
        
        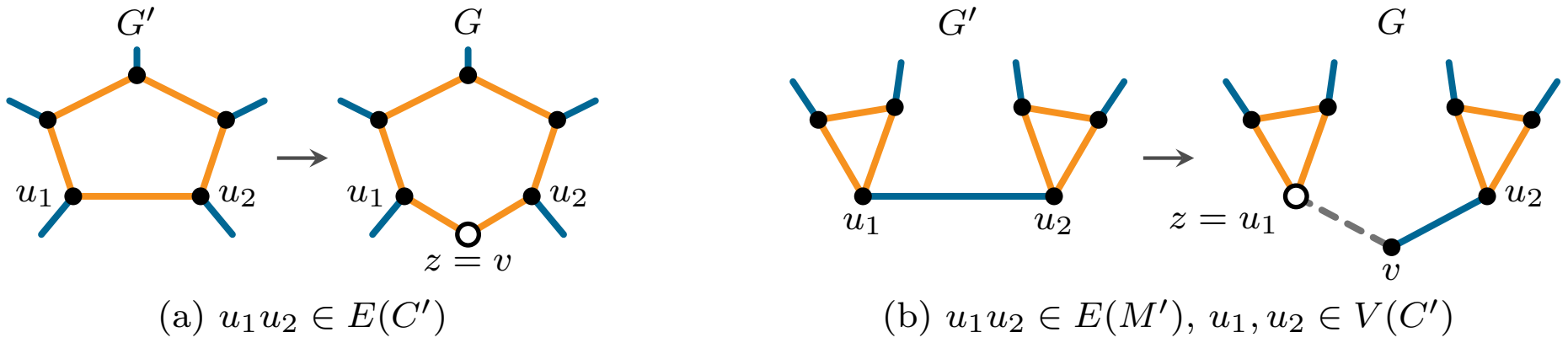
\begin{figure}[t]
    		\centering
    		\begin{tikzpicture}[scale=.5, every label/.style={font=\footnotesize, inner sep=1.5pt}]
    			\begin{scope}
    				\node[font=\footnotesize] at (1,3.75) {$G'$};
    				\coordinate (u1) at (0,1); \coordinate (u2) at (2,1);
    				\coordinate (c) at (2.4,2.2); \coordinate (d) at (1,2.9); \coordinate (e) at (-.4,2.2);
    				\draw[matchedge] (u1) -- (-.5,.4) (u2) -- (2.5,.4) (c) -- (3,2.5) (d) -- (1,3.3) (e) -- (-1,2.5);
    				\draw[cycleedge] (u1) -- (u2) -- (c) -- (d) -- (e) -- (u1);
    				\node[dvert, label=left:{$u_1$}] at (u1) {};
    				\node[dvert, label=right:{$u_2$}] at (u2) {};
    				\foreach \p in {c,d,e} \node[dvert] at (\p) {};
    			\end{scope}
    			\draw[steparrow] (3.2,1.6) -- (4,1.6);
    			\begin{scope}[xshift=5.2cm]
    				\node[font=\footnotesize] at (1,3.75) {$G$};
    				\coordinate (u1) at (0,1); \coordinate (u2) at (2,1); \coordinate (v) at (1,.4);
    				\coordinate (c) at (2.4,2.2); \coordinate (d) at (1,2.9); \coordinate (e) at (-.4,2.2);
    				\draw[matchedge] (u1) -- (-.5,.4) (u2) -- (2.5,.4) (c) -- (3,2.5) (d) -- (1,3.3) (e) -- (-1,2.5);
    				\draw[cycleedge] (u1) -- (v) -- (u2) -- (c) -- (d) -- (e) -- (u1);
    				\node[dvert, label=left:{$u_1$}] at (u1) {};
    				\node[dvert, label=right:{$u_2$}] at (u2) {};
    				\foreach \p in {c,d,e} \node[dvert] at (\p) {};
    				\node[zvert, label=below:{$z = v$}] at (v) {};
    			\end{scope}
    			\node[font=\footnotesize] at (3.6,-.9) {(a) $u_1u_2 \in E(C')$};
    			
    			\begin{scope}[xshift=12.4cm]
    				\node[font=\footnotesize] at (1.5,3.75) {$G'$};
    				\coordinate (u1) at (0,1); \coordinate (u2) at (3,1);
    				\coordinate (a1) at (-.7,2.2); \coordinate (a2) at (.5,2.4);
    				\coordinate (b1) at (2.5,2.4); \coordinate (b2) at (3.7,2.2);
    				\draw[matchedge] (a1) -- (-1.1,2.8) (a2) -- (.6,3.1) (b1) -- (2.4,3.1) (b2) -- (4.1,2.8);
    				\draw[cycleedge] (u1) -- (a1) -- (a2) -- (u1);
    				\draw[cycleedge] (u2) -- (b1) -- (b2) -- (u2);
    				\draw[matchedge] (u1) -- (u2);
    				\node[dvert, label=below:{$u_1$}] at (u1) {};
    				\node[dvert, label=below:{$u_2$}] at (u2) {};
    				\foreach \p in {a1,a2,b1,b2} \node[dvert] at (\p) {};
    			\end{scope}
    			\draw[steparrow] (16.8,1.6) -- (17.6,1.6);
    			\begin{scope}[xshift=19.2cm]
    				\node[font=\footnotesize] at (1.5,3.75) {$G$};
    				\coordinate (u1) at (0,1); \coordinate (u2) at (3,1); \coordinate (v) at (1.5,.2);
    				\coordinate (a1) at (-.7,2.2); \coordinate (a2) at (.5,2.4);
    				\coordinate (b1) at (2.5,2.4); \coordinate (b2) at (3.7,2.2);
    				\draw[matchedge] (a1) -- (-1.1,2.8) (a2) -- (.6,3.1) (b1) -- (2.4,3.1) (b2) -- (4.1,2.8);
    				\draw[cycleedge] (u1) -- (a1) -- (a2) -- (u1);
    				\draw[cycleedge] (u2) -- (b1) -- (b2) -- (u2);
    				\draw[freeedge] (u1) -- (v);
    				\draw[matchedge] (v) -- (u2);
    				\node[zvert, label=below left:{$z = u_1$}] at (u1) {};
    				\node[dvert, label=right:{$u_2$}] at (u2) {};
    				\node[dvert, label=below:{$v$}] at (v) {};
    				\foreach \p in {a1,a2,b1,b2} \node[dvert] at (\p) {};
    			\end{scope}
    			\node[font=\footnotesize] at (17.2,-.9) {(b) $u_1u_2 \in E(M')$, $u_1, u_2 \in V(C')$};
    		\end{tikzpicture}
    		\caption{The choice of $z$ (white) and $M'_{\J}$ (blue edges in $G$). The grey dashed edge $u_1v$ is not yet assigned.}
    		\label{fig: z and M'}
    	\end{figure}
        
		Since $V(T')\cap V(\J) = \emptyset$, every edge of $\J$ except the edges incident to $v$ are either edges of $C'$ or of $M'$. By ($\text{P}_2$) the vertices in $V(\J)\setminus (B \cup \{v\})$ are of degree~3 and, hence,
		$V(M'_{\J})=V(\J)\setminus (B \cup \{z\})$.	
		
		\medskip
		\noindent
		\textbf{Claim:} \textit{There is a matching $M_{\J}$ of $\J$ and a vertex $b \in B$ such that $V(M_{\J}) = (V(\J)\setminus B) \cup \{b\}$.}
		
		\noindent
		$\ulcorner$ 
		First, we show that
		\begin{equation} \label{eq: alter claim}
			\text{there exists a matching $N$ in $\J$
				such that $V(\J)\setminus B \subseteq V(N)$.}
		\end{equation}
		We construct a graph $\J^+$ of even order: First, we add edges to $\J$ such that $B$ forms a clique and second, if~$|V(\J)|$ is odd, then we add a new vertex $x$ adjacent precisely to the vertices of $B$.
		In the following lines, we prove that each subset $U \subseteq V(\J^+)$ satisfies \eqref{eq: tutte-condition}.
		If $U = \emptyset$, then~\eqref{eq: tutte-condition} is satisfied since $\J^+$ is connected and of even order.
		Otherwise $U \neq \emptyset$ and at most one odd component of $\J^+-U$ contains vertices of $B \cup \{x\}$.
		By~$q$ we denote the number of the other odd components of $\J^+-U$, which are exactly the odd components of~$\J - (U\cap V(\J))$ disjoint from $B\cup \{x\}$.
		Let $O$ be an odd component of $\J - (U\cap V(\J))$ with $O \cap (B\cup \{x\}) = \emptyset$.
		The neighbourhoods and degrees of all vertices in $O$ are inherited from $G$. In particular $\bound_{\J}(O) = \bound_G(O)$ and~$|\bound_{\J}(O)| \geq 3$ with the one possible exception $v \in  O$; in this case $|\bound_{\J}(O)| \geq 2$.
		In analogy to the base case of this induction we obtain~$3q - 1 \leq 3|U \cap V(\J)|$ and, hence,
		\[\odd({\J}^+-U) \leq q + 1 \leq  |U \cap V(\J)| + 1 = 
		\begin{cases}
			|U|  & \text{if $x \in U$}, \\
			|U| + 1 & \text{if $x \notin U$}.
		\end{cases}
		\]
		Observation~\ref{obs: parity} allows us to strengthen the above bound to $\odd(\J^+-U) \leq |U|$. Theorem~\ref{thm: tutte-perfect-matching} yields that $\J^+$ has a perfect matching, whose restriction to $\J$ yields the desired matching. Altogether, we established~\eqref{eq: alter claim}.
		
		Since $z \in V(N) \setminus V(M'_{\J})$ there is a path component $P$ of 
		$N \cup M'_{\J}$ containing $z$ as an endvertex.
		The only vertices besides $z$ which are not covered by both $N$ and $M_{\J}'$ are in $B$ and, hence, the other end of $P$ is a vertex~$b \in B$.
		As a consequence of ($\text{P}_1$), no vertex of $B$ is covered by $M'_{\J}$.
		Altogether, the matching with the edge set $E(M'_{\J}) \Delta E(P)$ is as desired (see Figure~\ref{fig: claim}).
		\hfill \hfill
		$\lrcorner$

        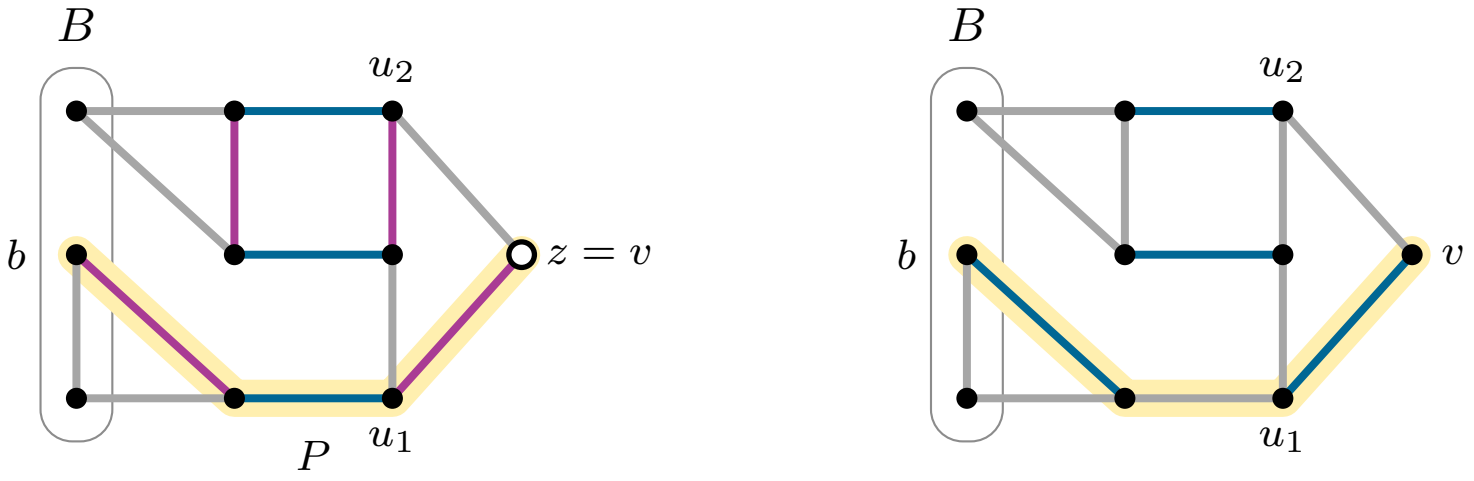
\begin{figure}[htb]
    		\centering
    		\begin{tikzpicture}[scale=.95, every label/.style={font=\footnotesize, inner sep=1.5pt}]
    			\begin{scope}
    				\coordinate (b1) at (0,0); \coordinate (b2) at (0,1); \coordinate (b3) at (0,2);
    					\coordinate (h1) at (1.1,0); \coordinate (h2) at (1.1,1); \coordinate (h3) at (1.1,2);
    					\coordinate (u1) at (2.2,0); \coordinate (m) at (2.2,1); \coordinate (u2) at (2.2,2);
    					\coordinate (v) at (3.1,1);
    					\draw[black!45, rounded corners=6pt] (-.25,-.3) rectangle (.25,2.3);
    					\node[font=\small] at (0,2.6) {$B$};
    				\draw[pathhl] (v) -- (u1) -- (h1) -- (b2);
    				\draw[stubedge] (b1) -- (b2) (b1) -- (h1) (b3) -- (h3) (b3) -- (h2) (u1) -- (m) (v) -- (u2);
    				\draw[matchedge] (h1) -- (u1) (h2) -- (m) (h3) -- (u2);
    				\draw[nedge] (v) -- (u1) (m) -- (u2) (h1) -- (b2) (h2) -- (h3);
    				\foreach \p in {b1,b2,b3,h1,h2,h3,u1,m,u2} \node[dvert] at (\p) {};
    				\node[zvert, label=right:{$z = v$}] at (v) {};
    				\node[font=\footnotesize, left=6pt] at (b2) {$b$};
    				\node[font=\footnotesize, below=2pt] at (u1) {$u_1$};
    				\node[font=\footnotesize, above=2pt] at (u2) {$u_2$};
    				\node[font=\footnotesize] at (1.65,-.4) {$P$};
    			\end{scope}
    			\begin{scope}[xshift=6.2cm]
    				\coordinate (b1) at (0,0); \coordinate (b2) at (0,1); \coordinate (b3) at (0,2);
    					\coordinate (h1) at (1.1,0); \coordinate (h2) at (1.1,1); \coordinate (h3) at (1.1,2);
    					\coordinate (u1) at (2.2,0); \coordinate (m) at (2.2,1); \coordinate (u2) at (2.2,2);
    					\coordinate (v) at (3.1,1);
    					\draw[black!45, rounded corners=6pt] (-.25,-.3) rectangle (.25,2.3);
    					\node[font=\small] at (0,2.6) {$B$};
    				\draw[pathhl] (v) -- (u1) -- (h1) -- (b2);
    				\draw[stubedge] (b1) -- (b2) (b1) -- (h1) (b3) -- (h3) (b3) -- (h2) (u1) -- (m) (m) -- (u2) (v) -- (u2) (h2) -- (h3) (h1) -- (u1);
    				\draw[matchedge] (v) -- (u1) (h1) -- (b2) (h2) -- (m) (h3) -- (u2);
    				\foreach \p in {b1,b2,b3,h1,h2,h3,u1,m,u2,v} \node[dvert] at (\p) {};
    				\node[font=\footnotesize, right=2pt] at (v) {$v$};
    				\node[font=\footnotesize, left=6pt] at (b2) {$b$};
    				\node[font=\footnotesize, below=2pt] at (u1) {$u_1$};
    				\node[font=\footnotesize, above=2pt] at (u2) {$u_2$};
    			\end{scope}
    		\end{tikzpicture}
    		\caption{The step in the claim for the graph $\J$ of Figure~\ref{fig: notation} (here $z = v$). On the left: edges of $M'_{\J}$ are blue and edges of the matching $N$ from~\eqref{eq: alter claim} are purple. The component of $N \cup M'_{\J}$ containing $z$ is the highlighted path $P$ from $z$ to $b \in B$. On the right: exchanging the edges along $P$ yields the matching $M_{\J} = M'_{\J} \Delta P$ (blue), which covers $(V(\J) \setminus B) \cup \{b\}$.}
    		\label{fig: claim}
    	\end{figure}
		
\begin{figure}[t]
		\centering
		\begin{tikzpicture}[scale=.95, every label/.style={font=\footnotesize, inner sep=1.5pt}]
			\coordinate (t1) at (0,1); \coordinate (t2) at (0,2);
			\coordinate (t3) at (1,0); \coordinate (t4) at (1,1); \coordinate (t5) at (1,2);
			\coordinate (b1) at (2.2,0); \coordinate (b2) at (2.2,1); \coordinate (b3) at (2.2,2);
			\coordinate (h1) at (3.3,0); \coordinate (h2) at (3.3,1); \coordinate (h3) at (3.3,2);
			\coordinate (u1) at (4.4,0); \coordinate (m) at (4.4,1); \coordinate (u2) at (4.4,2);
			\coordinate (v) at (5.3,1);
			
			\draw[pathhl] (v) -- (u2) -- (m) -- (u1) -- (h1) -- (b1) -- (b2);
			\draw[treeedge] (t3) -- (t1) -- (t2) -- (t5) (t1) -- (t4);
			\draw[treeedge] (v) -- (u2) -- (m) -- (u1) -- (h1) -- (b1) -- (b2);
			\draw[treeedge] (b2) -- (t4);
			\draw[matchedge] (t3) -- (b1) (t5) -- (b3);
			\draw[matchedge] (v) -- (u1) (h1) -- (b2) (h2) -- (m) (h3) -- (u2);
			\draw[cycleedge] (b3) -- (h3) -- (h2) -- (b3);
			
			\foreach \p in {t1,t2,t3,t4,t5,b1,b2,b3,h1,h2,h3,u1,m,u2} \node[dvert] at (\p) {};
			\node[dvert, label=right:{$v$}] at (v) {};
			\node[font=\footnotesize, above=2pt] at (t4) {$t$};
			\node[font=\footnotesize, above right=1pt and 0pt] at (b2) {$b$};
			\node[font=\footnotesize, below=2pt] at (u1) {$u_1$};
			\node[font=\footnotesize, above=2pt] at (u2) {$u_2$};
			\node[font=\footnotesize] at (3.85,-.4) {$Q$};
		\end{tikzpicture}
		\caption{The final decomposition of $G$ for the example of Figures~\ref{fig: notation} and~\ref{fig: claim}: the tree $T = T' \cup Q + bt$ (green) with the $v$-$b$-path $Q$ highlighted, the matching $M$ (blue), and the 2-regular graph $C$ (orange).}
		\label{fig: final step}
	\end{figure}
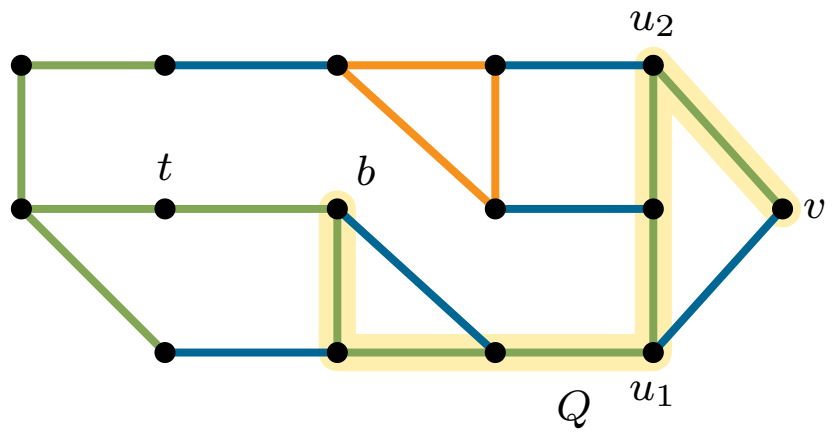

		\medskip
		Let $b$ and $M_{\J}$ be as in the Claim.
		It follows from ($\text{P}_2$) that every vertex of $\J-E(M_{\J})$ is of degree~2 except~$v$ and~$b$, which are of degree~1. Consequently, $\J-E(M_{\J})$ decomposes into a $v$-$b$-path $Q$ and a 2-regular graph.
		Let $t$ be the unique neighbour of $b$ in $M'$ and $M'_{T'}$ be the restriction of $M'$ to the vertices of $T'$.
		Let $M$ be the matching with $E(M) =  E(M_{\J}) \cup E(M'_{T'}) \cup (\bound_G(T)\setminus\{bt\})$.
		We obtain the desired decomposition as follows (see also Figure~\ref{fig: final step}):
        \(T \coloneqq T' \cup Q + bt,\) \(M\) as above, and \(C \coloneqq \J-E(M) -E(Q).\) \qedhere
	\end{proof}

	\begin{theorem}[2DC] \label{thm: 2dc true}
			Every fragile subcubic graph decomposes into a spanning tree and a matching.
	\end{theorem}
	
	\begin{proof}
		Let $G$ be a fragile subcubic graph.
		We prove the statement by induction on $|V(G)|$.
		If $|V(G)| = 1$, then~$T = G$ and $M = \emptyset$ form a suitable decomposition.
		If $|V(G)| = 2$, then $1 \leq |E(G)| \leq 2$ since the cubic graph with three parallel edges is not fragile. Clearly, both of the remaining cases satisfy the 2DC.
		From now on we assume that $|V(G)| > 2$ and that all graphs of order less than $G$ satisfy the 2DC.
		
		First assume that $G$ contains a bridge $u_1u_2$. By induction each of the two components of $G-u_1u_2$ decomposes into a spanning tree and a matching. We combine these decompositions in order to obtain a decomposition of~$G$: Add the bridge $u_1u_2$ to the union of the two spanning trees to obtain a spanning tree of $G$. The remaining edges of~$G$ form the vertex-disjoint union of the two matchings and, hence, are a matching of $G$.
		
		Finally we assume that $G$ is bridgeless. In particular, the deletion of a single vertex does not disconnect~$G$.
		If~$G$ contains precisely one degree-2 vertex $v$, then the Handshaking lemma yields $|E(G-v)| \geq |V(G-v)|$. Thus~$G-v$ contains a cycle. According to Lemma~\ref{lem: excluding-fragility} (applied to $U = \{v\}$) the graph $G$ is not fragile, a contradiction. Along the same lines, we obtain a contradiction if $|V_2(G)| = 0$ (where $v$ can be chosen arbitrarily).
		If $|V_2(G)| \geq 2$, then we may apply Theorem~\ref{lem: 3-decomp-for-subcubic} to obtain a decomposition of $G$ into a matching $M$, a 2-regular graph $C$, and a tree $T$ with~$V_1(T) \subseteq V_2(G) \subseteq V(T)$.
		Towards a contradiction, suppose that $C$ is not empty and, in particular,~$G-V(T)$ contains a cycle.
		According to Lemma~\ref{lem: excluding-fragility} (applied to $U = V(T)$) this contradicts the fragility of $G$.
		Therefore $C$ is empty, which implies that $T$ is a spanning tree of $G$.
		The tree $T$ and the matching~$M$ form the desired decomposition.
	\end{proof}

	\begin{theorem}[3DC]
		Every connected cubic graph decomposes into a spanning tree, a 2-regular graph, and a (possibly empty) matching.
	\end{theorem}

	\begin{proof}
		This is a direct consequence of Theorem~\ref{thm: 2dc3dc} and Theorem~\ref{thm: 2dc true}.
	\end{proof}
	
	\section{Variants of the new decomposition theorem}
	In the following, we prove that Theorem~\ref{thm: ma decomposition} and Theorem~\ref{lem: 3-decomp-for-subcubic} are equivalent.
	\begin{lemma} \label{lem: equiv-statements}
		Let $G$ be a connected bridgeless subcubic graph with $|V_2(G)| \geq 2$. Further let $M$ be a matching of~$G$, $C$ a 2-regular subgraph of $G$, and $T$ a tree in $G$ which satisfies $V_2(G) \subseteq V(T)$. The following are equivalent:

	\begin{enumerate}[(i)]
		\item $|E(M)| = |E(G)|-|V(G)|+1$, \label{itm: rank-condition}
		\item $V(C) \cap V(T) = \emptyset$,  \label{itm: disj-condition}
		\item $V_1(T) \subseteq V_2(G)$. \label{itm: subset-condition}
 	\end{enumerate}
	\end{lemma}

\begin{proof}
    We first prove that \ref{itm: disj-condition} and~\ref{itm: subset-condition} are equivalent:
	Let $l \in V_1(T)$. If $\deg_G(l) =2$, then $l$ is incident to an edge of $M$ in $G$. Otherwise $\deg_G(l) = 3$ and $l$ is incident to two edges of~$C$ in $G$.
	
	Now we prove that~\ref{itm: disj-condition} implies~\ref{itm: rank-condition}.
	Assuming that~\ref{itm: disj-condition} holds we construct a spanning tree of~$G$ containing $T$ as a subgraph as follows:
	Let $C_1, \dots, C_k$ be the components of $C$.
	For each component pick one edge $e_i \in E(C_i)$ and add all edges besides $e_i$ to $T$.
	The resulting graph $T'$ satisfies $V(T') = V(G)$ and is a disjoint union of $T$ and~$k$ paths.
	In order to establish connectivity, we construct a spanning tree $T''$ of $G$ containing $T'$ as a subgraph: for each~$C_i$ we add precisely one matching edge $m_i$ incident to $C_i$ to $T'$ in such a way that the resulting graph is a tree (which is feasible since $G$ is connected and all of the edges joining different components of $T'$ are edges of~$M$). Altogether $|E(T'')| = |E(T)| + |E(C)| - k + k = |E(G)|-|E(M)|$, yielding $|E(M)| = |E(G)|- |E(T'')|$.
	
	If \ref{itm: disj-condition} does not hold, then we can construct a spanning tree of $G$ containing $T$ in a similar fashion. However, the union of $T$ and the $k$ paths obtained from removing one edge per component is no longer vertex-disjoint. In particular, we need to add less than $k$ matching edges in order to complete this construction to a spanning tree, which results in a violation of~\ref{itm: rank-condition}.
\end{proof}
	
	
	{\small
		
		\bibliographystyle{abbrv}
		\bibliography{3-dc-is-true.bib}	
		
	}

\end{document}